\documentclass[hidelinks,onefignum,onetabnum]{siamart251216}
\usepackage{amssymb,mathtools,booktabs,array,microtype,placeins,needspace,cite}
\newcommand{\R}{\mathbb R}
\newcommand{\T}{\mathbb T}
\newcommand{\cG}{\mathcal G}
\newcommand{\elltwo}{\ell^2}
\newcommand{\norm}[1]{\lVert#1\rVert}
\newcommand{\abs}[1]{\lvert#1\rvert}
\newcommand{\ip}[2]{\langle#1,#2\rangle}

\headers{Adaptive Frame Modulation}{C. Zhu and F. Wang}
\title{Adaptive Frame Modulation for Neural Operators}

\author{Chenhui Zhu\thanks{School of Mathematics and Statistics, Xi'an Jiaotong University, Xi'an, Shaanxi, 710049, China (\email{chzhu@stu.xjtu.edu.cn}).} \and Fei Wang\thanks{Corresponding author. School of Mathematics and Statistics \& State Key Laboratory of Multiphase Flow in Power Engineering, Xi'an Jiaotong University, Xi'an, Shaanxi, 710049, China (\email{feiwang.xjtu@xjtu.edu.cn}). The work of this author was supported by the National Key R\&D Program of China (Grant No. 2025YFA1016400) and the National Natural Science Foundation of China (Grant No.\ 92470115).}}
\hypersetup{pdftitle={Adaptive Frame Modulation for Neural Operators}, pdfauthor={Chenhui Zhu and Fei Wang},pdfsubject={Parameterized representations, approximation, and PDE experiments}}

\begin{document}
\raggedbottom
\setlength{\textfloatsep}{12pt plus 2pt minus 2pt}
\setlength{\intextsep}{9pt plus 2pt minus 2pt}
\setlength{\floatsep}{8pt plus 2pt minus 1pt}
\setlength{\abovecaptionskip}{6pt}
\setlength{\belowcaptionskip}{6pt}
\setlength{\fromfoliotocopyright}{.2in} 
\maketitle
\begin{abstract}
We propose Adaptive Frame Modulation (AFM), which constructs input-dependent analysis and synthesis functions by applying two independently learned spatial multipliers to a reference frame. In the Fourier realization, both modulations are performed in physical space, so the spectral layer retains one forward and one inverse FFT per channel. For a moving-interface operator family in dimensions $d=1,2,3$, we prove that modulated Fourier spaces attain the optimal worst-case approximation rate $m^{-2/d}$ among interface-dependent linear output spaces of dimension at most $m$. Every fixed linear output space under the same dimension bound has worst-case error at least $c m^{-1/2}$ for some $c>0$. Among the models compared on five public benchmarks for partial differential equations, AFM achieves the lowest mean relative $L^2$ error on Darcy flow, Burgers, and Navier--Stokes. On the latter two tasks, its autoregressive forecast errors are 37\% and 35\% of the best baseline errors, respectively. On the Navier--Stokes benchmark, AFM trained on a $32\times32$ grid attains a relative $L^2$ error of $4.35\times10^{-2}$ on a $64\times64$ grid without retraining, compared with $9.04\times10^{-2}$ for FNO.

\end{abstract}



\section{Introduction}\label{sec:introduction}

Many applications require solving a partial differential equation (PDE) repeatedly for different coefficients, initial conditions, or domain geometries.
Neural operators approximate the corresponding solution maps from training data and can reduce the cost of subsequent predictions~\cite{kovachki2023neuraloperator}.

The representation of input and output fields is central to neural operator design. Attention-based operators construct nonlocal interactions through learned weights.
The Galerkin Transformer uses linear attention motivated by Petrov--Galerkin projection~\cite{galerkin}, while Transolver aggregates mesh-point features into learned slices and applies attention across the slices~\cite{transolver}. In models based on function expansions, the choice of functions determines how spatial structure is represented. The Fourier neural operator (FNO) acts on global Fourier modes~\cite{fno}, and spectral neural operators use Fourier or Chebyshev expansions to represent fields~\cite{sno}. Wavelet and multiwavelet operators use functions localized in space and scale to resolve features at different resolutions~\cite{wno,mwt}.

The functions used in an expansion can also be derived from training data. Proper orthogonal decomposition (POD) extracts modes from snapshots of the training fields. PODNO uses these modes in its spectral layers, and POD-DeepONet uses them to represent the output field~\cite{podno,poddeeponet}. Standard DeepONet learns its output functions through a trunk network~\cite{deeponet}, while the resolution independent neural operator (RINO) learns separate dictionaries for the input and output fields~\cite{rino}. After training, both standard DeepONet and RINO use input-dependent coefficients with output functions that are shared across inputs. The predictions of each model therefore lie in a fixed finite-dimensional output space.

A more expressive coefficient map cannot reduce the best-approximation error of a fixed output space. 
This limitation is particularly pronounced for solution 
families with moving discontinuities, whose Kolmogorov widths may decay slowly~\cite{arbeswidth,lanthalerdiscontinuities}. This motivates the use of input-dependent output spaces rather than a single space shared by all inputs.
Transported subspace methods do this by moving local approximation spaces along characteristic curves~\cite{transported}. 
The Holistic Physics Mixer (HPM) incorporates local field information through mode-dependent modulation of Laplace--Beltrami eigenfunctions~\cite{hpm}.
Adaptive Basis Learning (ABLE) uses the same family of input-dependent spatial weights for Fourier analysis and synthesis, with optional spectral mixing across components~\cite{able}. We propose Adaptive Frame Modulation (AFM), which uses two independently parameterized spatial multipliers for analysis and synthesis, each shared across all reference modes within a channel. In the Fourier realization, this construction requires only one forward and one inverse FFT per channel.

Previous work has established approximation and statistical learning bounds for neural operators based on fixed frames~\cite{hsz,rwz}. For Fourier AFM networks, constant gates already suffice for universal approximation on compact input sets. To quantify the benefit of adaptation at a given dimension, we consider a family of operators with a moving interface. We show that Fourier spaces modulated according to the interface position achieve a faster worst-case approximation rate than any fixed linear output space of the same dimension.

\Needspace{10\baselineskip}
Our main contributions are as follows.

\begin{enumerate}
  \item We construct a conditional spectral operator in which the analysis and synthesis functions are modulated by two independently learned spatial multipliers. Sharing each multiplier across reference modes permits an implementation with one forward and one inverse FFT per channel.

  \item For a moving-interface operator family, we establish a lower bound of $cm^{-1/2}$ for approximation in fixed linear output spaces and prove that interface-dependent Fourier spaces attain the optimal rate $m^{-2/d}$ for $d=1,2,3$. We also quantify the effect of approximating the spatial multipliers and the spectral operator.

  \item We evaluate the method on five PDE benchmarks and investigate the effects of spatial modulation, independent analysis and synthesis gates, and spectral parameterization. The largest accuracy improvements are observed in the autoregressive prediction of Burgers and Navier--Stokes solutions.
\end{enumerate}

The remainder of the paper is organized as follows. In Section~\ref{sec:afm}, we introduce AFM and derive its Fourier realization. Section~\ref{sec:analysis} develops the approximation and stability analysis and uses a moving-interface problem to compare fixed and adaptive output spaces. We evaluate the Fourier model numerically in Section~\ref{sec:experiments} and conclude in Section~\ref{sec:conclusions}.

\section{Adaptive Frame Modulation}\label{sec:afm}

\subsection{Modulated representation functions}\label{sec:afm:representation}

We construct an operator by learning both its representation functions and its action on their coefficients. Let $\mathcal H=L^2(\Omega)$, and choose a reference frame $\{\varphi_j\}_{j\in J}$ with a dual $\{\psi_j\}_{j\in J}$, so that
\begin{equation}\label{eq:afm:reference}
  f=\sum_{j\in J}\langle f,\varphi_j\rangle\psi_j,
  \qquad f\in\mathcal H.
\end{equation}
\Needspace{4\baselineskip}
The series converges in $\mathcal H$. For an orthonormal reference basis, $\psi_j=\varphi_j$. For complex-valued functions, inner products are linear in the first argument.

Given a conditioning field $z$, let $a_\theta[z]$ and $b_\theta[z]$ be two real-valued bounded spatial multipliers generated by neural networks. We refer to them as the analysis and synthesis gates, respectively. The modulated representation functions are defined by
\begin{equation}\label{eq:afm:functions}
  \varphi_j^z(x)=a_\theta[z](x)\varphi_j(x),\qquad
  \psi_j^z(x)=b_\theta[z](x)\psi_j(x).
\end{equation}
For fixed $z$, each multiplier can vary in space and is independent of the reference index $j$.

\subsection{Analysis and synthesis}\label{sec:afm:analysis}

Define the analysis operator $A_z$ and the synthesis operator $D_z$ by
\begin{equation}\label{eq:afm:maps}
  A_zf=\bigl(\langle f,\varphi_j^z\rangle\bigr)_{j\in J},
  \qquad D_zc=\sum_{j\in J}c_j\psi_j^z.
\end{equation}
Let $A_0,D_0$ denote the reference analysis and synthesis operators, and write $M_gf=gf$. Since the gates are real, $A_z=A_0M_{a_\theta[z]}$ and $D_z=M_{b_\theta[z]}D_0$. For the complete reference system, $D_0A_0=I$, so
\begin{equation}\label{eq:afm:defect}
  D_zA_z=M_{a_\theta[z]b_\theta[z]},\qquad
  \norm{I-D_zA_z}=\norm{1-a_\theta[z]b_\theta[z]}_\infty.
\end{equation}
We write $\norm{T}$ for the induced norm of a bounded linear operator $T$ and $\norm{g}_p$ for the $L^p$ norm of a spatial function $g$.
If $a_\theta[z]$ is bounded and bounded away from zero in absolute value, the modulated analysis functions form a frame, and choosing $b_\theta[z]=a_\theta[z]^{-1}$ gives a dual frame. More generally, bounded gates define bounded analysis and synthesis operators, even when the frame or duality conditions are not satisfied. In AFM, the two gates are independently parameterized without imposing the reciprocal constraint.

\subsection{Learning the coefficient action}\label{sec:afm:coefficients}

Let $R_\theta:\ell^2(J)\to\ell^2(J)$ be a learned bounded linear operator. The conditioning field $z$ determines the analysis and synthesis gates. The resulting layer acts on the input signal $f$ according to
\begin{equation}\label{eq:afm:layer}
  \mathcal K_\theta[z]f
  =D_zR_\theta A_zf
  =\sum_{i\in J}\bigl(R_\theta A_zf\bigr)_i\psi_i^z.
\end{equation}
For a fixed $z$, the layer is linear in $f$; using the hidden field as both condition and signal gives a map $z\mapsto\mathcal K_\theta[z]z$ that is generally nonlinear.

\begin{figure}[htbp]
  \centering
  \includegraphics[width=\linewidth]{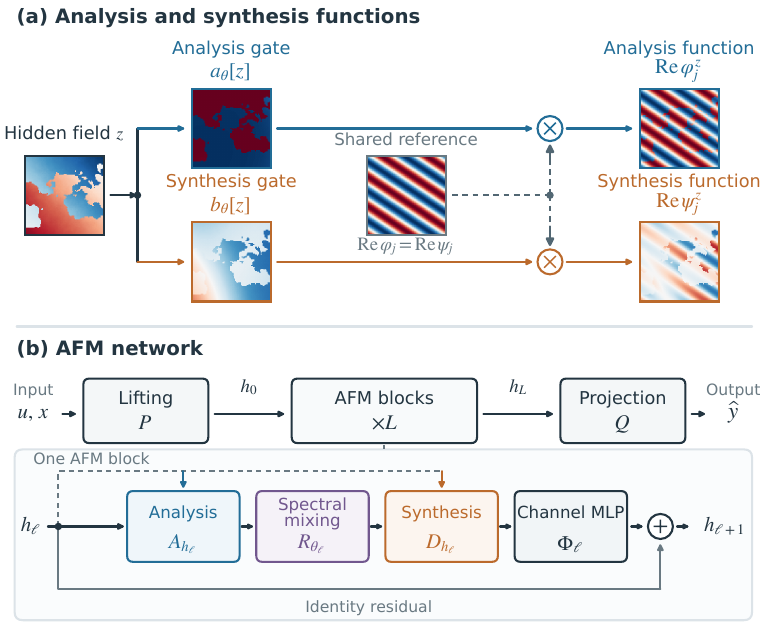}\par
  \caption{Adaptive frame modulation and network architecture. (a) The gate predictors use all channels of $z$ to produce an analysis gate and a synthesis gate for each channel. These gates multiply the shared reference functions pointwise. The Darcy example shows one channel, with real parts displayed for a single Fourier mode. (b) Pointwise lifting $P$, $L$ residual AFM blocks, and output projection $Q$. The expanded block uses $h_\ell$ as both signal and gate condition. Analysis $A_{h_\ell}$, frequencywise channel mixing $R_{\theta_\ell}$, and synthesis $D_{h_\ell}$ are followed by a pointwise channel MLP $\Phi_\ell$, whose output is added to $h_\ell$.}
  \label{fig:afm-construction}
\end{figure}

A finite model retains a chosen set of reference indices and learns a coefficient matrix on that set. This matrix may be dense or have a prescribed structure. Truncation introduces an approximation error and need not preserve exact reconstruction. For vector-valued fields, channel-specific gates modulate the common reference families, giving each channel its own analysis and synthesis functions. Each gate is shared across reference indices, while the coefficient operator $R_\theta$ may mix channels. Composing these conditional layers with pointwise maps and residual updates gives the full neural operator (Figure~\ref{fig:afm-construction}).

\FloatBarrier
\Needspace{7\baselineskip}
\subsection{A Fourier realization}\label{sec:afm:fourier}

On the normalized torus $\mathbb T^d$, take $\varphi_k=\psi_k=e^{2\pi i k\cdot x}$. Since the gates are real, $\langle f,a_\theta[z]\varphi_k\rangle=\mathcal F(a_\theta[z]f)(k)$, while $b_\theta[z]$ factors out of the synthesis sum. If the coefficient operator $R_\theta$ acts separately at each frequency, so that $(R_\theta c)(k)=R_\theta(k)c(k)$, then \eqref{eq:afm:layer} becomes
\begin{equation}\label{eq:afm:fourier}
  \mathcal K_\theta[z]f
  =b_\theta[z]\odot\mathcal F^{-1}
  \!\left[R_\theta(k)\mathcal F\bigl(a_\theta[z]\odot f\bigr)(k)\right].
\end{equation}
Here $\odot$ denotes pointwise multiplication within each channel, and $R_\theta(k)$ mixes channels at frequency $k$. Its entries can be learned directly, as in FNO~\cite{fno}, or generated from frequency coordinates by a shared network, as in AM-FNO~\cite{amfno}. We use the latter to share parameters across frequencies. 
At each stored frequency $k$, the network forms a convex combination of $p$ expert matrices,
\[
  H_\theta(k)=\sum\nolimits_{j=1}^{p}\omega_j(k)E_j(k),
  \qquad
  \omega_j(k)\geq 0,\qquad
  \sum\nolimits_{j=1}^{p}\omega_j(k)=1,
\]
where the weights $\omega_j(k)$ are generated from the frequency coordinates through a softmax function. We impose a common Frobenius norm bound $\norm{E_j(k)}_F\leq s$ for all $j$ and $k$. Consequently,
\[
  \norm{H_\theta(k)}_{\rm op}
  \leq \norm{H_\theta(k)}_F
  \leq \sum\nolimits_{j=1}^{p}\omega_j(k)\norm{E_j(k)}_F
  \leq s.
\]
Enforcing conjugate symmetry yields the effective spectral matrix $R_\theta(k)$ and preserves the uniform bound $\norm{R_\theta(k)}_F\leq s$ (Appendix~\ref{app:afmuat}).
The spectral kernel depends only on frequency, while the spatial gates adapt the analysis and synthesis functions to the hidden field. On a uniform grid, the layer uses one forward and one inverse FFT per channel.

The AFM block in Figure~\ref{fig:afm-construction}(b) uses the residual update
\begin{equation}\label{eq:afm:residual}
  h_{\ell+1}=h_\ell+\Phi_\ell\!\left(\mathcal K_{\theta_\ell}[h_\ell]h_\ell\right),
\end{equation}
where $\Phi_\ell$ is a pointwise GELU network. An affine lifting includes spatial coordinates, and a pointwise network projects the final hidden field to the output.

The Fourier reconstruction identities are detailed in Appendix~\ref{app:fourier}.
\FloatBarrier

\section{Approximation and Stability Analysis}\label{sec:analysis}

We first analyze coefficient approximation in parameterized representations and then quantify the benefit of adapting the output space.

\subsection{Approximation in parameterized frames}\label{sec:frameapprox}

Let $K$ be a nonempty compact metric space of inputs, let $Y$ be a real Hilbert space, and let $E:K\to\ell^2$ be a continuous input encoding. We enumerate the coefficient indices and use real and imaginary coordinates for complex coefficients. Write $\Pi_N:\ell^2\to\R^N$ for restriction to the first $N$ coordinates and $\iota_N=\Pi_N^*$ for extension by zero. Analysis and synthesis are bounded linear maps $A_u:Y\to\ell^2$ and $D_u:\ell^2\to Y$. The coefficient model is
\begin{equation}\label{eq:model}
  \widehat{\cG}(u)=D_u\iota_NQ(\Pi_ME(u)),\qquad u\in K.
\end{equation}

Let $\mathbf e_j$ denote the $j$th standard unit vector in $\ell^2$. The $j$th analysis coefficient is $(A_u y)_j=\langle y,A_u^*\mathbf e_j\rangle_Y$, so $A_u^*\mathbf e_j$ is the corresponding analysis function. A family $A_u$ is uniformly stable if, for some $0<\alpha\leq\beta<\infty$,
\begin{equation}\label{eq:framebounds}
  \alpha\norm{y}_Y^2\leq\norm{A_uy}_{\ell^2}^2
  \leq\beta\norm{y}_Y^2,\qquad y\in Y,\ u\in K.
\end{equation}
The lower bound in \eqref{eq:framebounds} makes $A_u^*A_u$ invertible, yielding the canonical synthesis operator
\begin{equation}\label{eq:canonicaldual}
  D_u=(A_u^*A_u)^{-1}A_u^*.
\end{equation}
This canonical synthesis satisfies
\begin{equation}\label{eq:dualidentity}
  D_uA_u=I_Y,\qquad \norm{A_u}\leq\sqrt\beta,
  \qquad \norm{D_u}\leq\alpha^{-1/2}.
\end{equation}
Appendix~\ref{app:stability} proves these bounds and a continuity estimate.

Once the synthesis family $(D_u)_{u\in K}$ is prescribed, the role of $Q$ in \eqref{eq:model} is to predict coefficients from the encoded input. For each $M,N$, let $\mathfrak Q_{M,N}$ be a class of networks that can uniformly approximate any continuous map from a compact set $C_0\subset\R^M$ to $\R^N$.

\begin{theorem}[Approximation with prescribed synthesis]\label{thm:uat}
  Let $D_u:\ell^2\to Y$ be any family of bounded linear maps with $C_D=\sup_{u\in K}\norm{D_u}<\infty$, and let $\cG:K\to Y$. If a continuous map $F:E(K)\to\ell^2$ satisfies $D_uF(E(u))=\cG(u)$ for every $u\in K$, then, for each $\varepsilon>0$, there exist $M,N\in\mathbb N$ and $Q\in\mathfrak Q_{M,N}$ such that
  \begin{equation}\label{eq:uat}
    \sup_{u\in K}\norm{\cG(u)-D_u\iota_NQ(\Pi_ME(u))}_Y<\varepsilon.
  \end{equation}
\end{theorem}

If $E$ is injective, every continuous coefficient map on $K$ factors continuously through $E$.

\begin{corollary}[Universal approximation with frames]\label{cor:frames}
  Suppose that $E$ is injective, $A_u$ satisfies \eqref{eq:framebounds}, and $u\mapsto A_uy$ is continuous for each $y\in Y$. With canonical synthesis \eqref{eq:canonicaldual}, \eqref{eq:uat} holds for every continuous $\cG:K\to Y$.
\end{corollary}

The proofs of Theorem~\ref{thm:uat} and Corollary~\ref{cor:frames} are given in Appendix~\ref{app:approximation}.

We next turn from the coefficient model \eqref{eq:model} to the Fourier AFM networks of Section~\ref{sec:afm:fourier}. For the universal approximation result in Theorem~\ref{thm:afmuat}, we make the following assumptions on the frequency matrices $R_\theta(k)$ and the network architecture.

The coefficient operator $R_\theta$ acts at each frequency $k$ through a matrix $R_\theta(k)$. Within each layer, one network generates these matrices from a fixed rescaling of $k$ and shares its parameters across frequencies. Each layer has its own parameters. Write $\mathcal R_\theta=\mathcal F^{-1}R_\theta\mathcal F$ for the corresponding operator in physical space. For matrices, $\norm{\cdot}_{\rm op}$ and $\norm{\cdot}_F$ denote the Euclidean operator norm and the Frobenius norm, respectively. For each channel width, assume that the matrices satisfy $R_\theta(-k)=\overline{R_\theta(k)}$ and $\sup_{\theta,k}\norm{R_\theta(k)}_F\leq s$ for some $s>0$. We also assume that, on any finite set of frequencies, the shared network can approximate, to arbitrary accuracy, any prescribed conjugate-symmetric matrix data of Frobenius norm less than $s$.

At each point $x$, an affine map lifts the input $u(x)$ and its spatial coordinates $\xi(x)$ to $C$ channels. We use either Cartesian coordinates $\xi(x)=x$ on $[0,1)^d$ or a continuous injective embedding $\xi:\T^d\to\R^r$. Each residual block \eqref{eq:afm:residual} uses a pointwise GELU network of widths $C\to4C\to C$ with biases, and the output projection can realize an affine map. The channel width, network depth, and width of the shared network may increase. The gates can be chosen to be constant, with $a=b=t$ for some $0<t<1$.

\begin{theorem}[Universal approximation of Fourier AFM networks]\label{thm:afmuat}
  Under the preceding conditions, let $K\subset L^2(\T^d;\R^{d_{\rm in}})$ be compact and let $\cG:K\to L^2(\T^d;\R^{d_{\rm out}})$ be continuous. For every $\varepsilon>0$, there exists a finite Fourier AFM network $\cG_\theta$ such that
  \begin{equation}\label{eq:afmuat}
    \sup_{u\in K}\norm{\cG(u)-\cG_\theta(u)}_{L^2}<\varepsilon.
  \end{equation}
\end{theorem}

The proof approximates a finite Fourier neural operator by AFM blocks with constant gates. On compact sets of fields, the Fourier tails become uniformly small as the cutoff increases, and the uniform bound on the spectral matrices controls their contribution to the approximation error. Thus the constant-gate subclass is already universal.

\begin{corollary}[Frequency matrices from a mixture of experts]\label{cor:moeuat}
  Assume that distinct integer modes have distinct frequency features. The experts share a GELU hidden layer with biases and adjustable width, and each expert has its own affine output map. Each expert matrix is bounded using the radial map
  \[
    B_s(Z)=s\tanh(\norm{Z}_F/s)\,Z/\norm{Z}_F,\qquad B_s(0)=0.
  \]
  Fix any integer $p\geq1$. A softmax mixture of $p$ such experts with conjugate symmetry enforced satisfies the spectral assumptions of Theorem~\ref{thm:afmuat}. Under the remaining assumptions of that theorem, \eqref{eq:afmuat} follows.
\end{corollary}

At a fixed nondegenerate frequency scale, Gaussian Fourier features distinguish the integer modes almost surely, as required by Corollary~\ref{cor:moeuat}. The proofs of Theorem~\ref{thm:afmuat} and Corollary~\ref{cor:moeuat} are given in Appendix~\ref{app:afmuat}. We now estimate how accurately the model in \eqref{eq:model} reconstructs the target output from the $N$ coefficients predicted by $Q$.

\begin{theorem}[Error bound for the coefficient model]\label{thm:error}
  Let $A_u,D_u$ be uniformly bounded families and let $\cG:K\to Y$ be bounded. Set $c(u)=A_u\cG(u)$ and
  \[
    \delta=\sup_{u\in K}\norm{I_Y-D_uA_u},\qquad
    C_D=\sup_{u\in K}\norm{D_u},\qquad
    B_G=\sup_{u\in K}\norm{\cG(u)}_Y.
  \]
  For a map $Q:\R^M\to\R^N$, define
  \[
    \tau_N=\sup_{u\in K}\norm{c(u)-\iota_N\Pi_Nc(u)}_{\ell^2},\qquad
    \varepsilon_{\rm coeff}=\sup_{u\in K}
    \norm{\Pi_Nc(u)-Q(\Pi_ME(u))}_2.
  \]
  If $\varepsilon_{\rm coeff}<\infty$, then
  \begin{equation}\label{eq:errorbound}
    \sup_{u\in K}\norm{\cG(u)-\widehat{\cG}(u)}_Y
    \leq\delta B_G+C_D\tau_N+C_D\varepsilon_{\rm coeff}.
  \end{equation}
\end{theorem}

For the modulation in Section~\ref{sec:afm:analysis}, take $A_u=A_{z(u)}$ and $D_u=D_{z(u)}$, where $z(u)$ is the conditioning field. Then $\delta=\sup_u\norm{1-a_\theta[z(u)]b_\theta[z(u)]}_\infty$. If the gate family does not depend on $N$, then $\delta$ is independent of $N$ and vanishes for reciprocal analysis and synthesis gates. If $c$ is continuous, compactness of $c(K)$ gives $\tau_N\to0$ as $N\to\infty$. Appendix~\ref{app:reconstruction} gives the proof of Theorem~\ref{thm:error}.

\subsection{Adaptive approximation of moving interfaces}\label{sec:moving}

The truncation error in Theorem~\ref{thm:error} depends on the choice of representation. For the moving-interface family considered below, we compare a single output space used for all interface positions with output spaces that adapt to the interface position. Under the same dimension bound $m$, the adaptive spaces achieve a faster decay of the worst-case approximation error as $m$ increases. Let $d\in\{1,2,3\}$ and $Y=L^2(\T^d;\mathbb C)$, where $\T^d=(\R/\mathbb Z)^d$ has normalized Lebesgue measure. Inner products are linear in the first argument. Set $L_0=-\Delta+\mu$ on periodic $H^2(\T^d)$, with $\mu>0$. For $d=2,3$, write $x=(x_1,x')$ and fix $\phi\in C(\T^{d-1};\R)$; for $d=1$, omit $x'$ and set $\phi=0$. Given $\eta>0$, define
\begin{equation}\label{eq:movinggates}
  h_q(x)=\mathbf1_{[0,1/2)}(x_1-\phi(x')-q),\qquad
  b_q=1+\eta h_q,\qquad a_q=b_q^{-1},\qquad q\in\T.
\end{equation}
In \eqref{eq:movinggates}, $x_1-\phi(x')-q$ is taken modulo one. The fixed profile $\phi$ determines the shape of the two interfaces, while $q$ translates them together in the $x_1$ direction. Consider the conditional operator family
\begin{equation}\label{eq:resolventfamily}
  T_q=M_{b_q}L_0^{-1}M_{a_q},\qquad M_gf=gf.
\end{equation}
The operator has the factorization \eqref{eq:afm:fourier}, with condition $h_q$ and prescribed Fourier multiplier $(\mu+4\pi^2|k|^2)^{-1}$. For an integer $N\geq0$, define
\[
  P_Nf=\sum_{|k|_\infty\leq N}\widehat f(k)e^{2\pi i k\cdot x},
  \qquad m_N=(2N+1)^d.
\]
Here $k\in\mathbb Z^d$ and $|k|$ denotes its Euclidean norm.

For each integer $m\geq1$, let $V\subset Y$ be a single linear subspace used for all interface positions. For adaptive approximation, let $(V_q)_{q\in\T}$ be a family of linear subspaces of $Y$, one for each interface position. We require $\dim V\leq m$ and $\dim V_q\leq m$ for every $q\in\T$. The corresponding worst-case errors are
\begin{equation}\label{eq:spaceerrors}
  \begin{aligned}
    e_m^{\rm fixed}    & =\inf_{\dim V\leq m}\ \sup_{q\in\T}\ \sup_{\norm{f}_2\leq1} \operatorname{dist}(T_qf,V), \\
    e_m^{\rm adaptive} & =\inf_{\{V_q:\,\dim V_q\leq m\}}\ \sup_{q\in\T}\ \sup_{\norm{f}_2\leq1} \operatorname{dist}(T_qf,V_q).
  \end{aligned}
\end{equation}
All spaces are linear subspaces of $Y$. Adaptive spaces may depend on $q$, but not on $f$.

\begin{theorem}[Adaptive versus fixed-space approximation]\label{thm:separation}
  For each integer $N\geq0$ and each $q\in\T$, the range of $T_{q,N}=M_{b_q}P_NL_0^{-1}P_NM_{a_q}$ lies in the $m_N$-dimensional space $M_{b_q}\operatorname{ran}P_N$. The truncation error satisfies
  \begin{equation}\label{eq:adaptiveupper}
    \sup_{q\in\T}\norm{T_q-T_{q,N}}
    \leq\frac{1+\eta}{\mu+4\pi^2(N+1)^2}.
  \end{equation}
  There exist positive constants $c=c(\mu,\eta)$, $C_-=C_-(d,\mu,\eta)$, and $C_+=C_+(d,\mu,\eta)$ such that, for all integers $m\geq1$,
  \begin{equation}\label{eq:fixedlower}
    e_m^{\rm fixed}\geq cm^{-1/2},\qquad
    C_-m^{-2/d}\leq e_m^{\rm adaptive}\leq C_+m^{-2/d}.
  \end{equation}
  Consequently,
  \begin{equation}\label{eq:separationrates}
    \frac{e_m^{\rm fixed}}{e_m^{\rm adaptive}}
    \geq\frac{c}{C_+}m^{2/d-1/2}.
  \end{equation}
  The constants are independent of the interface profile $\phi$.
\end{theorem}

\begin{proof}
  Since $P_N$ commutes with $L_0^{-1}$,
  \[
    T_q-T_{q,N}=M_{b_q}(I-P_N)L_0^{-1}M_{a_q}.
  \]
  The Fourier eigenvalues of $L_0^{-1}$ are $(\mu+4\pi^2|k|^2)^{-1}$. Thus $\norm{b_q}_\infty\leq1+\eta$ and $\norm{a_q}_\infty\leq1$ give \eqref{eq:adaptiveupper}. The range of $T_{q,N}$ lies in $V_{q,N}=M_{b_q}\operatorname{ran}P_N$, of dimension $m_N$. For arbitrary $m\geq1$, choose $N=\lfloor(m^{1/d}-1)/2\rfloor$. Then $m_N\leq m$ and $m^{1/d}<2N+3\leq3(N+1)$, which proves the adaptive upper bound.

  For the fixed-space lower bound, integration in $x_1$ gives
  \[
    B=\norm{b_q}_2=(1+\eta+\eta^2/2)^{1/2},\qquad f_q=b_q/B.
  \]
  Since $\norm{f_q}_2=1$, $a_qb_q=1$, and $L_0^{-1}1=\mu^{-1}$,
  \begin{equation}\label{eq:outputfamily}
    y_q:=T_qf_q=\frac{1+\eta h_q}{\mu B}.
  \end{equation}
  Let $H=\mathbf1_{[0,1/2)}$ on $\T$ and $v_n(x)=e^{2\pi in(x_1-\phi(x'))}$. Integration in $x_1$ gives $\ip{v_n}{v_\ell}=\delta_{n\ell}$, and
  \[
    h_q=\sum_{n\in\mathbb Z}\widehat H(n)e^{-2\pi inq}v_n,
    \qquad |\widehat H(n)|=\frac{|\sin(\pi n/2)|}{\pi|n|}\quad(n\ne0).
  \]
  Translation in $x_1$ preserves the error of each Fourier partial sum, so the series converges in $L^2(\T;Y)$. For a space $V$ of dimension at most $m$, let $P$ be its orthogonal projection and $\overline y=\int_\T y_q\,dq$. Orthogonality in $q$ then yields
  \begin{equation}\label{eq:averagederror}
    \int_\T\norm{(I-P)y_q}_2^2\,dq
    =\norm{(I-P)\overline y}_2^2
    +\sum_{n\ne0}\frac{\eta^2|\widehat H(n)|^2}{\mu^2B^2}
    \norm{(I-P)v_n}_2^2.
  \end{equation}
  Only odd modes contribute to the sum. Order them as $\xi_{2r-1}=v_{2r-1}$ and $\xi_{2r}=v_{-(2r-1)}$, and set
  \[
    c_* =\frac{\eta^2}{\mu^2B^2\pi^2},\qquad
    \lambda_{2r-1}=\lambda_{2r}=\frac{c_*}{(2r-1)^2},\qquad r\geq1.
  \]
  Then $\lambda_j$ is nonincreasing and $\lambda_j\geq c_*/j^2$. For $w_j=\norm{P\xi_j}_2^2$, Bessel's inequality gives $0\leq w_j\leq1$ and $\sum_jw_j\leq m$. Hence
  \[
    \sum_j\lambda_jw_j
    \leq\sum_{j=1}^m\lambda_jw_j
    +\lambda_m\left(m-\sum_{j=1}^m w_j\right)
    \leq\sum_{j=1}^m\lambda_j.
  \]
  Dropping the nonnegative mean term in \eqref{eq:averagederror} gives
  \[
    \int_\T\operatorname{dist}(y_q,V)^2\,dq
    \geq\sum_{j>m}\lambda_j
    \geq\frac{c_*}{m+1}\geq\frac{c_*}{2m}.
  \]
  Taking the supremum in $q$ and then the infimum over $V$ proves the fixed-space bound with $c=\sqrt{c_*/2}$.

  For the adaptive lower bound, set $N=\lceil m^{1/d}\rceil$ and $U=M_{b_0}\operatorname{ran}P_N$. Since multiplication by $b_0$ is invertible, $\dim U=(2N+1)^d>m$. For any subspace $V_0\subset Y$ with $\dim V_0\leq m$, let $P_{V_0}$ be its orthogonal projection. The map $P_{V_0}T_0:U\to V_0$ has a nonzero kernel. Choose a unit vector $f$ in this kernel. Then $a_0f\in\operatorname{ran}P_N$ and $T_0f$ is orthogonal to $V_0$. Using $b_0\geq1$, $a_0\geq(1+\eta)^{-1}$, and the Fourier eigenvalues of $L_0^{-1}$, we obtain
  \[
    \begin{aligned}
      \operatorname{dist}(T_0f,V_0)=\norm{T_0f}_2 & \geq\frac{\norm{a_0f}_2}{\mu+4\pi^2dN^2} \\
                                                 & \geq\frac{1}{(1+\eta)(\mu+4\pi^2dN^2)}.
    \end{aligned}
  \]
  As $N\leq2m^{1/d}$ and $m\geq1$, the last bound is at least $C_-m^{-2/d}$ with $C_-=[(1+\eta)(\mu+16\pi^2d)]^{-1}$. Since $V_0$ is arbitrary and the supremum over $q$ includes $q=0$, the adaptive lower bound follows. Combining the fixed-space lower bound with the adaptive upper bound gives \eqref{eq:separationrates}.
\end{proof}

Since $\operatorname{dist}(T_qf,V)$ is the error of the best approximation to $T_qf$ in $V$, the fixed-space lower bound holds for any choice of coefficients. For $d=1,2,3$, the exponent $2/d-1/2$ in \eqref{eq:separationrates} is positive, so the adaptive spaces achieve a strictly faster worst-case approximation rate. The two-sided bound in \eqref{eq:fixedlower} shows that $m^{-2/d}$ is optimal in order among the interface-dependent linear output spaces defined in \eqref{eq:spaceerrors}.
\subsection{Gate approximation and neural realization}\label{sec:gateapprox}

The moving-interface approximation $T_{q,N}$ uses the exact gates $a_q$ and $b_q$, so its error arises solely from Fourier truncation. In $T_{q,N}$, the spectral step is $S_N=P_NL_0^{-1}P_N$. We allow the implementation to use approximate gates and a bounded linear operator $\widetilde S_N$ in place of $S_N$. The smoothing property of $L_0^{-1}$ allows us to measure each gate error in spatial $L^2$. We then construct pointwise networks that take the interface indicator $h_q$ as input and realize both gates exactly up to a common scaling factor.

\Needspace{6\baselineskip}
\begin{theorem}[Gate and spectral implementation error]\label{thm:gateerror}
  In the setting of Theorem~\ref{thm:separation}, fix an integer $N\geq0$ and put
  \[
    S_N=P_NL_0^{-1}P_N,\qquad
    C_{\mu,d}=\left(\sum_{k\in\mathbb Z^d}
    (\mu+4\pi^2|k|^2)^{-2}\right)^{1/2}.
  \]
  Let $\widetilde a_q,\widetilde b_q$ be real measurable gates with $A_*:=\sup_q\norm{\widetilde a_q}_\infty<\infty$ \newline and $B_*:=\sup_q\norm{\widetilde b_q}_\infty<\infty$. Let $\widetilde S_N:Y\to Y$ be a bounded linear operator, and define
  \[
    \varepsilon_a=\sup_q\norm{a_q-\widetilde a_q}_2,\qquad
    \varepsilon_b=\sup_q\norm{b_q-\widetilde b_q}_2,\qquad
    \varepsilon_R=\norm{S_N-\widetilde S_N}.
  \]
  Then $\widetilde T_{q,N}=M_{\widetilde b_q}\widetilde S_NM_{\widetilde a_q}$ satisfies
  \begin{equation}\label{eq:gateerror}
    \sup_q\norm{T_q-\widetilde T_{q,N}}
    \leq\frac{1+\eta}{\mu+4\pi^2(N+1)^2}
    +C_{\mu,d}(\varepsilon_b+B_*\varepsilon_a)
    +A_*B_*\varepsilon_R.
  \end{equation}
\end{theorem}

If $A_*$ and $B_*$ are bounded independently of $N$ and $\varepsilon_a+\varepsilon_b+\varepsilon_R=O(m_N^{-2/d})$, then \eqref{eq:gateerror} gives $\sup_q\norm{T_q-\widetilde T_{q,N}}=O(m_N^{-2/d})$. Appendix~\ref{app:gateerror} gives the proof of Theorem~\ref{thm:gateerror}.

For the neural realization, we set $\widetilde S_N=S_N$, so the spectral error in \eqref{eq:gateerror} vanishes.

\begin{proposition}[Pointwise neural realization of the gates]\label{prop:neuralgates}
  Let $\rho=[2(1+\eta)]^{-1}$. There exist two pointwise networks $g_a,g_b$, each with one GELU hidden unit and a $\tanh$ output activation, whose parameters depend only on $\eta$. For every $q\in\T$, they satisfy
  \[
    g_a(h_q(x))=\rho a_q(x),\qquad g_b(h_q(x))=\rho b_q(x).
  \]
  With these gates and the prescribed spectral operator $S_N$, a single Fourier AFM layer of the form \eqref{eq:afm:fourier} maps $f$ to $\rho^2T_{q,N}f$. Scaling the target to $\rho^2T_q$ multiplies the errors in \eqref{eq:spaceerrors} and \eqref{eq:adaptiveupper} by $\rho^2$ and preserves the ratio in \eqref{eq:separationrates}.
\end{proposition}

\begin{proof}
  Let $\sigma$ be GELU, so that $\sigma(0)=0$ and $\sigma(1)>0$. For $v_0,v_1\in(0,1)$, the network
  \[
    g(t)=\tanh\left(\operatorname{arctanh}(v_0)
    +\frac{\operatorname{arctanh}(v_1)-\operatorname{arctanh}(v_0)}{\sigma(1)}
    \sigma(t)\right)
  \]
  satisfies $g(0)=v_0$ and $g(1)=v_1$. Choose the pairs $(\rho,\rho/(1+\eta))$ and $(\rho,\rho(1+\eta))$ for the two networks. Since $h_q$ takes only the values zero and one, these networks realize the stated gates, and $M_{\rho b_q}S_NM_{\rho a_q}=\rho^2T_{q,N}$. For any linear space $V$, $\operatorname{dist}(\rho^2y,V) =\rho^2\operatorname{dist}(y,V)$. Homogeneity of the operator norm gives the same scaling in \eqref{eq:adaptiveupper}.
\end{proof}
\FloatBarrier

\section{Numerical Experiments}\label{sec:experiments}

\subsection{Experimental setup}\label{sec:experimentalsetup}

Table~\ref{tab:setup} summarizes the tasks. Darcy and Navier--Stokes use the FNO benchmark datasets~\cite{fno}. Burgers uses the PDEBench \texttt{Nu0.001} dataset~\cite{pdebench}, and Airfoil and Pipe use the Geo-FNO datasets~\cite{geofno}.

\begin{table}[!htbp]
  \centering\small
  \caption{Datasets, inputs, and prediction targets for the main AFM experiments at test time. Training and test counts refer to input--output pairs for static tasks and to trajectories for time-dependent tasks.}
  \label{tab:setup}
  \setlength{\tabcolsep}{3pt}
  \begin{tabular}{@{}lllcc@{}}
    \toprule
    Task           & Input                        & Prediction target                & Train/test & Spatial grid \\
    \midrule
    Darcy          & Diffusion coefficient $a$    & Steady-state solution $u$        & 1000/200   & $85\times85$ \\
    Airfoil        & Mesh node coordinates        & Mach number field                & 1000/200   & $221\times51$ \\
    Pipe           & Mesh node coordinates        & Horizontal velocity field        & 1000/200   & $129\times129$ \\
    Navier--Stokes & Vorticity, frames 1--10       & Vorticity, frames 11--20        & 1000/200   & $64\times64$ \\
    Burgers        & Initial state $u(\cdot,0)$   & Solution at steps $1,\ldots,40$  & 9000/1000  & $256$ \\
    \bottomrule
  \end{tabular}
\end{table}

Darcy, Airfoil, and Pipe are static problems. For Burgers, AFM predicts the next state from the current one. For the main Navier--Stokes comparison, AFM uses the preceding ten vorticity fields to predict the next field. The single-frame variant starts from frame 10 and predicts the same target frames using only the current field. At test time, AFM uses its own predictions to advance each forecast.

We trained each main AFM model on a single NVIDIA GeForce RTX 5090 GPU and evaluated it at epoch 500 (Appendix~\ref{app:training}). For each baseline we trained for Table~\ref{tab:main}, we report the test-set mean from one run on the same test samples as AFM. On Burgers, AFM and the 14 baselines reported in the table use the same data split, one-step training objective, learning rate schedule, and number of optimizer updates.

\subsection{Accuracy across PDE tasks}\label{sec:benchmarkaccuracy}

Among the models in Table~\ref{tab:main}, AFM has the lowest mean relative $L^2$ error on Darcy, Burgers, and Navier--Stokes. HPM gives the lowest mean error on Airfoil and LinearNO on Pipe, with AFM close to both. On Burgers and Navier--Stokes, AFM's mean space--time errors are 37\% and 35\% of those of the best baselines, OFormer and LinearNO, respectively. Table~\ref{tab:burgers-cost} in Appendix~\ref{app:training} gives parameter counts and training times for Burgers.

\begin{table}[!htbp]
  \centering\footnotesize\setlength{\tabcolsep}{2pt}
  \renewcommand{\arraystretch}{0.95}
  \medmuskip=1mu
  \caption{Mean relative $L^2$ test errors on five PDE benchmarks (table entries multiplied by $10^3$). AFM entries give the mean $\pm$ sample standard deviation over three runs. Boldface and underlining mark the lowest and second-lowest means in each column. A dash indicates that no result is reported.}
  \label{tab:main}
  \begin{tabular}{@{}lccccc@{}}
    \toprule
    Method                               & Darcy                        & Airfoil              & Pipe                        & Navier--Stokes                & Burgers \\
    \midrule
    FNO \cite{fno}                       & $10.800$                     & \textnormal{-}       & \textnormal{-}              & $143.736$                     & $19.888$ \\
    Geo-FNO \cite{geofno}                & $10.800$                     & $13.800$             & $6.700$                     & $156.000$                     & \textnormal{-} \\
    LSM \cite{lsm}                       & $7.010$                      & $6.390$              & $5.200$                     & $153.500$                     & $625.030$ \\
    GNOT \cite{gnot}                     & $10.500$                     & $7.600$              & $4.700$                     & $134.000$                     & $73.328$ \\
    Transolver \cite{transolver}         & $5.700$                      & $5.300$              & $3.300$                     & $89.482$                      & $210.526$ \\
    HPM \cite{hpm}                       & $4.590$                      & $\boldsymbol{4.720}$ & $3.000$                     & $79.408$                      & $28.314$ \\
    AM-FNO (MLP) \cite{amfno}            & $\underline{4.210}$          & $5.640$              & $3.440$                     & $85.100$                      & $105.253$ \\
    U-Net \cite{unet}                    & $8.000$                      & $7.900$              & $6.500$                     & $198.200$                     & $324.540$ \\
    OFormer \cite{oformer}               & $12.400$                     & $18.300$             & $9.590$                     & $188.958$                     & $\underline{15.084}$ \\
    MWT \cite{mwt}                       & $7.022$                      & $7.500$              & $7.700$                     & $186.230$                     & $53.667$ \\
    U-NO \cite{uno}                      & $11.300$                     & $7.800$              & $10.000$                    & $137.822$                     & $49.975$ \\
    MgNO \cite{mgno}                     & $4.736$                      & \textnormal{-}       & \textnormal{-}              & $125.206$                     & $15.136$ \\
    LinearNO \cite{linearno}             & $5.404$                      & $\underline{4.900}$  & $\boldsymbol{2.400}$        & $\underline{73.088}$          & $27.770$ \\
    F-FNO \cite{ffno}                    & $9.920$                      & $10.000$             & $5.990$                     & $115.100$                     & $32.631$ \\
    LNO \cite{lno}                       & $6.300$                      & $5.100$              & $2.600$                     & $84.500$                      & $15.761$ \\
    \midrule
    AFM (ours)                           & $\boldsymbol{3.331\pm0.001}$ & $4.931\pm0.457$      & $\underline{2.597\pm0.242}$ & $\boldsymbol{25.331\pm1.275}$ & $\boldsymbol{5.580\pm0.133}$ \\
    \bottomrule
  \end{tabular}
  \par\smallskip
  \begin{minipage}{\linewidth}\footnotesize
    On Burgers, all models predict 40 steps autoregressively from $t=0$. On Navier--Stokes, the tabulated AFM and the baselines we trained use frames 1--10 to forecast frames 11--20. Starting from frame 10 alone, the single-frame AFM gives a space--time relative $L^2$ error of $15.342\pm1.871$ for the same forecast, in the units of the table. Appendix~\ref{app:sources} lists the sources of the published baseline values.
  \end{minipage}
\end{table}

\begin{figure}[!htbp]
  \centering
  \includegraphics[width=.90\linewidth]{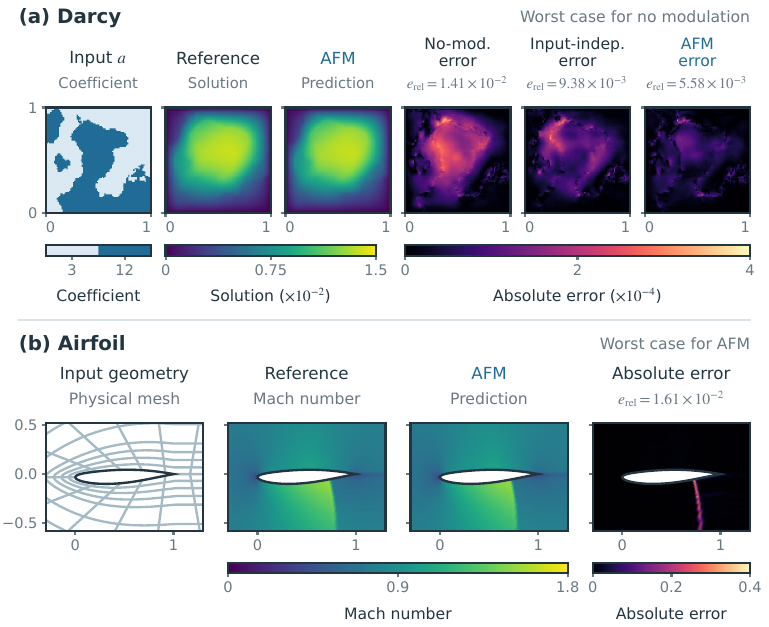}\par
  \caption{Predicted fields and absolute errors. (a) Darcy sample with the largest relative $L^2$ error for no modulation (No-mod.). Input-indep.\ denotes input-independent gates. (b) Airfoil sample with the largest AFM error, shown near the wing. Reference and predicted fields share a scale within each task, as do the Darcy error maps. Labels give full-mesh relative $L^2$ errors.}
  \label{fig:fields}
\end{figure}

In the Darcy example, the central region of elevated error is smaller with AFM than with no modulation (Figure~\ref{fig:fields}a). In the Airfoil example, AFM captures the sharp Mach-number transition below the wing, with the largest local errors concentrated in a narrow band along the transition (Figure~\ref{fig:fields}b).

\begin{figure}[!htbp]
  \centering
  \includegraphics[width=.90\linewidth]{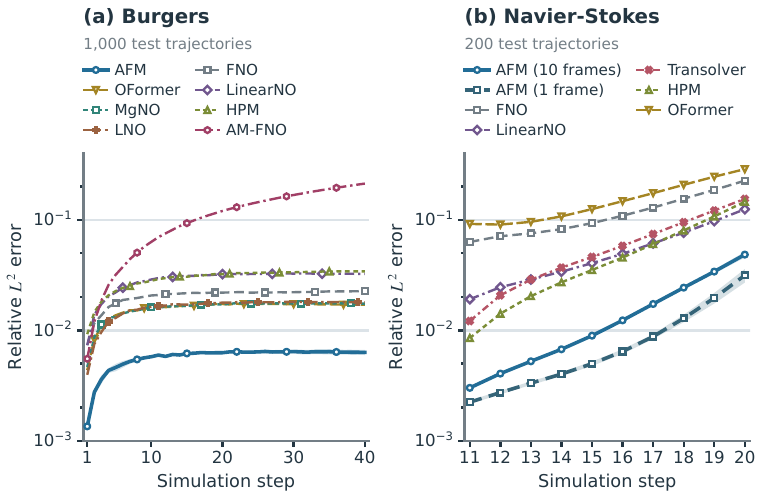}\par
  \caption{Test-set mean spatial relative $L^2$ error by frame. (a) All Burgers models forecast steps 1--40 recursively from frame 0. AM-FNO denotes the MLP variant. (b) Navier--Stokes forecasts cover frames 11--20. AFM (10 frames) and the baselines start with frames 1--10, and AFM (1 frame) with frame 10. AFM curves show three-run means with shading for $\pm$ one sample standard deviation. Baseline curves show one run.}
  \label{fig:temporal}
\end{figure}

For our temporal runs, Table~\ref{tab:main} reports the relative $L^2$ error over the full forecast, while Figure~\ref{fig:temporal} shows the spatial relative $L^2$ error at each predicted frame. On Burgers, AFM's mean error levels off in the second half of the forecast, reaching $6.32\times10^{-3}$ at step 40. On Navier--Stokes, the ten-frame and single-frame AFM variants reach $4.85\times10^{-2}$ and $3.15\times10^{-2}$, respectively, at frame 20. On both tasks, each AFM curve lies below all the displayed baselines at every forecast step.

\FloatBarrier

\subsection{Ablation studies}
\label{sec:ablation}

We compare gates and spectral parameterizations on Darcy and Navier--Stokes and vary the number of frequency experts on Darcy. Within each task, all variants use the same data split and a training budget of 500 epochs.

\subsubsection{Modulation and spectral parameterization}

For each task, the AFM reference in Table~\ref{tab:gate-spectral} (separate analysis and synthesis gates) uses the same three runs as Table~\ref{tab:main}. On Navier--Stokes, all variants use frames 1--10 to forecast frames 11--20 autoregressively.

AFM uses two separate networks to predict the analysis and synthesis gates from the current hidden field. The shared gate uses one predictor for both ($a=b$). Input-independent gates use Fourier features of position in place of the current hidden field. With no modulation, $a=b=1$.

Reciprocal gates enforce $ab=1$, eliminating the reconstruction defect in Theorem~\ref{thm:error}. Let $r_\ell$ denote the output of a single gate predictor applied to $h_\ell$. We set $a=e^{s_\ell}$ and $b=e^{-s_\ell}$, with $s_\ell=\tanh(r_\ell)$ for bounded reciprocal gates and $s_\ell=r_\ell$ for unbounded reciprocal gates. The variant with direct spectral matrices retains the AFM gates and learns the channel matrix $R_\theta(k)$ directly at each frequency, as in FNO. It also uses a different initialization and omits the Frobenius norm constraint.

\begin{table}[!htbp]
  \centering\small\setlength{\tabcolsep}{5pt}
  \caption{Relative $L^2$ test errors for AFM variants with different gates or spectral parameterizations (entries multiplied by $10^3$). Values are means $\pm$ sample standard deviations over three seeds, except where noted. Navier--Stokes uses the space--time error in \eqref{eq:trajectorymetric} over ten autoregressive prediction steps. Boldface and underlining mark the lowest and second-lowest means in each column.}
  \label{tab:gate-spectral}
  \begin{tabular}{@{}lcc@{}}
    \toprule
    Variant                                    & Darcy                              & Navier--Stokes \\
    \midrule
    Separate analysis and synthesis gates      & $\boldsymbol{3.331\pm0.001}$       & $\boldsymbol{25.331\pm1.275}$ \\
    Shared analysis and synthesis gate ($a=b$) & $\underline{3.361\pm0.016}$        & $\underline{28.361\pm1.817}$ \\
    Input-independent gates                    & $3.546\pm0.104$                   & $60.908\pm5.253$ \\
    No modulation                              & $3.800\pm0.061$                   & $51.495\pm11.739$ \\
    Bounded reciprocal gates                   & $3.625\pm0.072$                   & $37.745\pm6.106$ \\
    Unbounded reciprocal gates                 & $10.423^{\dagger}$                & $\textnormal{---}^{\ddagger}$ \\
    Direct spectral matrices                   & $8.020\pm0.388$                   & $88.818\pm1.199$ \\
    \bottomrule
  \end{tabular}
  \par\smallskip
  \begin{minipage}{\linewidth}\footnotesize
    $\dagger$ One finite test result, one non-finite training loss, and one run not started.\par
    $\ddagger$ Two runs produced non-finite rollout errors after completing training, and one encountered a non-finite training loss.
  \end{minipage}
\end{table}

AFM gives the lowest mean error on both tasks, followed by the model with a shared gate. Relative to no modulation, AFM reduces mean error by about 12\% on Darcy and 51\% on Navier--Stokes. The models with input-independent gates match AFM in parameter count and improve on no modulation only on Darcy.

Bounded reciprocal gates have a lower mean error than no modulation on both tasks. On Navier--Stokes, their mean spatial relative $L^2$ error is close to that of AFM at the first prediction step (0.00295 versus 0.00302), but higher at the tenth step (0.07991 versus 0.04849).

\Needspace{3\baselineskip}
The models with direct spectral matrices have higher mean errors and use more parameters than AFM (37.067M versus 1.195M on Darcy and 78.315M versus 5.342M on Navier--Stokes).

\begin{figure}[!t]
  \centering
  \includegraphics[width=\linewidth]{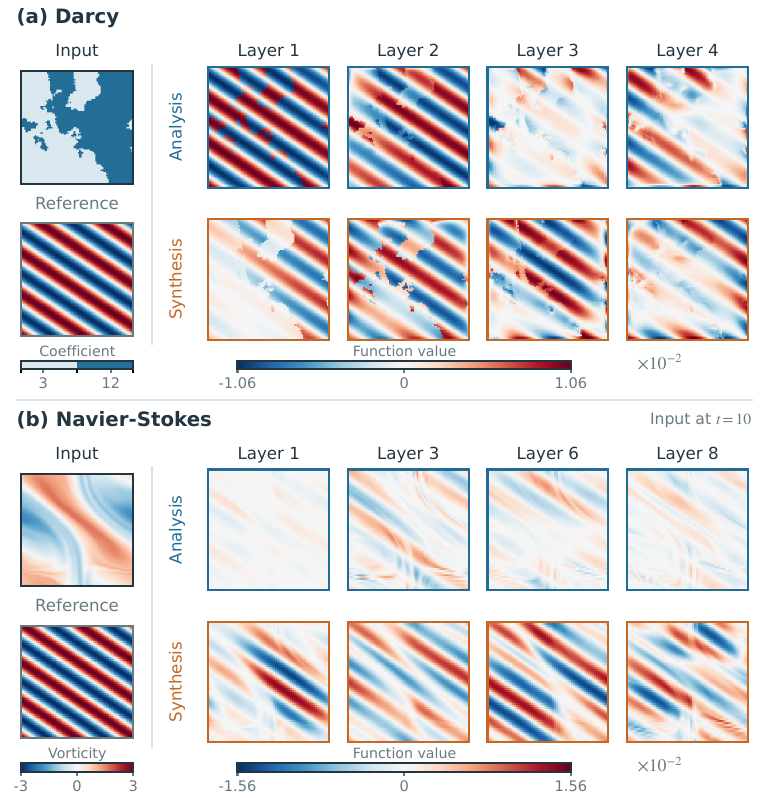}\par
  \caption{Layerwise modulation of the Fourier mode $(k_y,k_x)=(3,2)$. The Darcy sample (a) and Navier--Stokes trajectory (b) are at the 75th and 45th percentiles of their respective AFM test errors. Panel (b) uses the single-frame AFM shown in Figure~\ref{fig:temporal}(b). Within each task, the channel index is fixed across layers, and the real parts of the analysis and synthesis functions share a color scale.}
  \label{fig:modulation}
\end{figure}

Figure~\ref{fig:modulation} shows distinct analysis and synthesis profiles for the same Fourier mode, with both profiles varying across layers.

\subsubsection{Number of frequency experts}

On Darcy, increasing the number of frequency experts used to form $R_\theta(k)$ from one to four reduces the mean test error by $2.4\%$ (Table~\ref{tab:experts}). The mean error rises again with eight or sixteen experts. We use four experts in the main experiments.

\begin{table}[htbp]
  \centering\small\setlength{\tabcolsep}{3pt}\medmuskip=1mu
  \caption{Darcy frequency-expert ablation. Relative $L^2$ errors are scaled by $10^3$. Entries are means and sample standard deviations over three runs. The four-expert reference uses the main benchmark runs. The lowest mean is bold and the second lowest is underlined.}
  \label{tab:experts}
  \begin{tabular}{@{}lccccc@{}}
    \toprule
    Frequency experts    & 1               & 2                           & 4                            & 8               & 16 \\
    \midrule
    Relative $L^2$ error & $3.414\pm0.012$ & $\underline{3.352\pm0.025}$ & $\boldsymbol{3.331\pm0.001}$ & $3.384\pm0.040$ & $3.396\pm0.045$ \\
    \bottomrule
  \end{tabular}
\end{table}

\FloatBarrier
\subsection{Zero-shot resolution transfer}\label{sec:resolution}

We train AFM and FNO on Navier--Stokes vorticity fields subsampled from $64^2$ to $32^2$. Both models use eight layers and 48 channels to predict the next vorticity field from a single input frame. For direct evaluation on the $64^2$ grid, each model starts from the fine-grid field at frame 10 and predicts the next ten fields on that grid. For comparison, we start from the $32^2$ subsample, run the same model on the coarse grid, and interpolate each prediction to $64^2$ by periodic bilinear interpolation.

\begin{table}[!htbp]
  \centering\small
  \caption{Navier--Stokes resolution transfer for models trained at $32^2$. We report the mean and sample standard deviation of the space--time relative $L^2$ error over three runs.}
  \label{tab:cross-relative_l2}
  \begin{tabular}{@{}lcc@{}}
    \toprule
    Method              & $32^2$                & $64^2$ \\
    \midrule
    FNO \cite{fno}      & $0.093723\pm0.001999$ & $0.090421\pm0.002260$ \\
    FNO (interpolation) & $0.093723\pm0.001999$ & $0.118781\pm0.001006$ \\
    AFM                 & $0.033715\pm0.001660$ & $0.043502\pm0.001664$ \\
    AFM (interpolation) & $0.033715\pm0.001660$ & $0.098072\pm0.000314$ \\
    \bottomrule
  \end{tabular}
\end{table}

\Needspace{3\baselineskip}
On the fine grid, AFM has about half the mean space--time relative $L^2$ error of FNO (0.0435 versus 0.0904, Table~\ref{tab:cross-relative_l2}). For both models, direct fine-grid forecasts have lower mean error than interpolated coarse-grid forecasts.

\FloatBarrier
\section{Conclusions}\label{sec:conclusions}

We introduced Adaptive Frame Modulation (AFM), a neural operator that modulates reference functions with separate input-dependent spatial gates for analysis and synthesis. In its Fourier realization, a mixture of experts parameterizes the channel-mixing matrix at each frequency, and each layer uses one forward FFT and one inverse FFT. We proved that Fourier AFM networks can approximate continuous operators uniformly on compact sets of periodic $L^2$ fields. For the moving-interface family in dimensions $d=1,2,3$, adapting the Fourier space to the interface position attains the optimal worst-case rate $m^{-2/d}$ among interface-dependent linear output spaces of dimension at most $m$. Across five PDE benchmarks, AFM was competitive on Airfoil and Pipe and achieved the lowest mean test error among the models compared on Darcy flow, Burgers, and Navier--Stokes. It also produced accurate Navier--Stokes forecasts on a finer grid without retraining.

\bigskip

\FloatBarrier
\appendix

\Needspace{10\baselineskip}
\section{Frame foundations and approximation}\label{app:frames}

\subsection{Canonical synthesis}\label{app:stability}

\begin{theorem}[Uniform stability and continuity]\label{thm:stability}
  Under \eqref{eq:framebounds}, canonical synthesis \eqref{eq:canonicaldual} satisfies \eqref{eq:dualidentity} and
  \begin{equation}\label{eq:dualperturb}
    \norm{D_u-D_v}\leq
    (\alpha^{-1}+2\beta\alpha^{-2})\norm{A_u-A_v},\qquad u,v\in K.
  \end{equation}
  In particular, operator norm continuity of $A_u$ implies operator norm continuity of $D_u$.
\end{theorem}

\begin{proof}
  Set $S_u=A_u^*A_u$. The frame bounds give $\alpha I\leq S_u\leq\beta I$, so $S_u$ is invertible and $\norm{S_u^{-1}}\leq\alpha^{-1}$. Consequently, $D_uA_u=I_Y$ and $\norm{A_u}\leq\sqrt\beta$. Since $D_uD_u^*=S_u^{-1}$, $\norm{D_u}\leq\alpha^{-1/2}$. Moreover,
  \[
    S_u-S_v=(A_u-A_v)^*A_u+A_v^*(A_u-A_v),\qquad
    \norm{S_u-S_v}\leq2\sqrt\beta\norm{A_u-A_v}.
  \]
  Using $S_u^{-1}-S_v^{-1}=S_u^{-1}(S_v-S_u)S_v^{-1}$ gives
  \[
    \begin{aligned}
      \norm{D_u-D_v} & \leq\norm{S_u^{-1}}\norm{A_u-A_v} +\norm{S_u^{-1}-S_v^{-1}}\norm{A_v} \\
                     & \leq(\alpha^{-1}+2\beta\alpha^{-2})\norm{A_u-A_v}.
    \end{aligned}
  \]
\end{proof}

\subsection{Coefficient approximation}\label{app:approximation}

\begin{proof}[Proof of Theorem~\ref{thm:uat}]
  Put $c(u)=F(E(u))$ and $C=\max\{1,C_D\}$. The set $c(K)$ is compact. The projections $\iota_N\Pi_N$ converge strongly to the identity and have norm one. A finite net of $c(K)$ therefore gives uniform convergence on this set. Given $t>0$, choose $N$ such that
  \[
    \sup_{u\in K}\norm{c(u)-\iota_N\Pi_Nc(u)}<t.
  \]
  Coordinate polynomials on $\ell^2$ separate points of the compact set $E(K)$ and contain the constants. The Stone-Weierstrass theorem, applied to each component of $\Pi_NF$, gives some $M$ and a polynomial map $p:\R^M\to\R^N$ such that
  \[
    \sup_{z\in E(K)}\norm{\Pi_NF(z)-p(\Pi_Mz)}<t.
  \]
  Density of $\mathfrak Q_{M,N}$ on $\Pi_ME(K)$ gives $Q$ with $\sup_{z\in E(K)}\norm{p(\Pi_Mz)-Q(\Pi_Mz)}<t$. Since $D_uc(u)=\cG(u)$,
  \[
    \begin{aligned}
      \sup_{u\in K}\norm{\cG(u)-D_u\iota_NQ(\Pi_ME(u))} & \leq C_D\sup_u\norm{c(u)-\iota_N\Pi_Nc(u)} \\
                                                        & \quad+C_D\sup_u\norm{\Pi_Nc(u)-Q(\Pi_ME(u))}<3Ct.
    \end{aligned}
  \]
  Taking $t=\varepsilon/(4C)$ proves the claim.
\end{proof}

\begin{proof}[Proof of Corollary~\ref{cor:frames}]
  Set $c(u)=A_u\cG(u)$. If $u_n\to u$, then
  \[
    \norm{c(u_n)-c(u)}
    \leq\sqrt\beta\norm{\cG(u_n)-\cG(u)}
    +\norm{(A_{u_n}-A_u)\cG(u)}\longrightarrow0.
  \]
  Thus $c$ is continuous. A continuous injection from the compact set $K$ into $\ell^2$ has a continuous inverse on its image. Therefore $F=c\circ E^{-1}$ is continuous on $E(K)$. By \eqref{eq:dualidentity}, $D_uF(E(u))=\cG(u)$ and $\sup_u\norm{D_u}\leq\alpha^{-1/2}$, so Theorem~\ref{thm:uat} applies.
\end{proof}

\subsection{Universal approximation by Fourier AFM}\label{app:afmuat}

\begin{proof}[Proof of Theorem~\ref{thm:afmuat}]
  We first record how finite frequency approximation controls the action of a spectral kernel. Let $\mathcal C\subset L^2(\T^d;\R^C)$ be compact, and let $S(k)$ obey conjugate symmetry and $\sup_k\norm{S(k)}_F<s$. Write $\mathcal S=\mathcal F^{-1}S\mathcal F$, and let $P_J$ retain $|k|_\infty\leq J$. If $\max_{|k|_\infty\leq J}\norm{R_\theta(k)-S(k)}_{\rm op}<\delta$, then Parseval's identity gives
  \begin{equation}\label{eq:afm:compactkernel}
    \sup_{v\in\mathcal C}\norm{(\mathcal R_\theta-\mathcal S)v}_2
    \leq\delta\sup_{v\in\mathcal C}\norm{v}_2
    +2s\sup_{v\in\mathcal C}\norm{(I-P_J)v}_2.
  \end{equation}
  Strong convergence of $P_J$, a finite net of $\mathcal C$, and $\norm{I-P_J}\leq1$ make the second term tend to zero. Choosing $J$ and then $\delta$ proves uniform approximation on $\mathcal C$. The same estimate holds when $R_\theta(k)$ is set to zero for $|k|_\infty>J$; hence the approximating blocks may use finitely many modes.

  Apply Corollary~\ref{cor:frames} with fixed real Fourier analysis and synthesis, Fourier input encoding, and GELU coefficient networks. It gives a globally continuous map $G_0(u)=\mathcal F^{-1}\iota_NQ(\Pi_M\mathcal Fu)$ with $\sup_{u\in K}\norm{\cG(u)-G_0(u)}_2<\varepsilon/4$; real Fourier coordinates are understood. The FNO approximation theorem~\cite[Theorem~5]{fnouat}, with input and output regularity zero, supplies a finite Fourier network $\mathcal N$ satisfying $\sup_{u\in K}\norm{G_0(u)-\mathcal N(u)}_2<\varepsilon/4$. GELU is smooth, nonpolynomial, and globally Lipschitz, as the theorem requires. The hidden layers of $\mathcal N$ have the form
  \[
    v_{\ell+1}=\sigma(W_\ell v_\ell+\mathcal P_\ell v_\ell+b_\ell),
    \qquad \mathcal P_\ell=\mathcal F^{-1}P_\ell\mathcal F,
  \]
  where $\sigma$ is GELU. The construction in the cited proof gives matrix symbols $P_\ell$ with finite support. Adding zero channels gives all hidden layers the same width $n$.

  Choose a single two-layer GELU map $\widetilde b(\xi(x))$ approximating all bias fields $b_\ell(x)$ in $L^2$. Continuous periodic functions are dense in $L^2$. They can be approximated by GELU networks on the coordinate cube~\cite{leshno}; for an embedding $\xi$, they factor continuously through the compact set $\xi(\T^d)$, where the same theorem applies. Each Fourier layer has Lipschitz constant at most $L_\sigma(\norm{W_\ell}_{\rm op}+\sup_k\norm{P_\ell(k)}_{\rm op})$. Replacing the biases therefore changes the final output by at most a fixed finite linear combination of their $L^2$ errors. Choose these errors so that the resulting network $\widetilde{\mathcal N}$ satisfies $\sup_{u\in K}\norm{\mathcal N(u)-\widetilde{\mathcal N}(u)}_2<\varepsilon/4$.

  We now realize $\widetilde{\mathcal N}$ using AFM blocks with prescribed bounded symbols. Lift to channels containing the initial field $v_0$, the coordinates, and zeros for the bias and auxiliary channels. Enlarge the channel width $C$ so that $4C$ accommodates the hidden units of $\widetilde b$. With constant gates $a=b=t$, a constant symbol $\lambda_0 I/t^2$ and a pointwise map populate the bias channels with $\widetilde b(\xi(x))$ while leaving all other channels unchanged. Here $\lambda_0>0$ is small enough to keep the symbol's Frobenius norm below $s$. The pointwise map reads $\xi(x)$ by dividing the coordinate channels by $\lambda_0$. The state now has the form $h=(v,p,w,0)$, where $p$ stores the coordinates and all bias fields and $w\in\R^n$ is initially zero.

  For layer $\ell$, prescribe a symbol $S_\ell(k)$ whose action is
  \[
    S_\ell(k)(v,p,w,0)
    =\frac{\lambda}{t^2}(v,p,P_\ell(k)v,0).
  \]
  Take $\lambda>0$ small enough that all symbols have Frobenius norm below $s$. Their gated response is $\lambda(v,p,\mathcal P_\ell v,0)$. For $z=(z_v,z_p,z_w,z_0)$, set
  \begin{equation}\label{eq:afm:embedphi}
    \Phi_\ell(z)=\left(
    \sigma\!\left(\frac{W_\ell z_v+z_w+z_{p,\ell}}{\lambda}\right)
    -\frac{z_v}{\lambda},\ 0,\ 0,\ 0\right),
  \end{equation}
  where $z_{p,\ell}$ selects the bias for layer $\ell$. Since $\sigma(r)-\sigma(-r)=r$, this map uses at most $3n$ GELU hidden units, hence at most $4C$. The residual update is exactly
  \[
    (v,p,0,0)\longmapsto
    (\sigma(W_\ell v+\mathcal P_\ell v+\widetilde b_\ell),p,0,0).
  \]
  The original linear output map reads the first $n$ channels. The same GELU identity realizes this map with $2n\leq4C$ hidden units in the implemented output network.

  It remains to replace the prescribed symbols by generated kernels. All ideal intermediate states form compact sets in $L^2$, since the lifting and the finitely many blocks are continuous. For a fixed pointwise map $\Phi_\ell$, every generated block has Lipschitz constant at most $L_\ell=1+t^2s\operatorname{Lip}(\Phi_\ell)$. By \eqref{eq:afm:compactkernel}, its error on the ideal intermediate set can be made smaller than any $\eta_\ell>0$. If $e_\ell$ is the uniform state error after $\ell$ blocks, including bias preparation, then
  \[
    e_0=0,\qquad e_{\ell+1}\leq L_\ell e_\ell+\eta_\ell.
  \]
  For $m$ blocks, this gives
  \[
    e_m\leq\sum_{\ell=0}^{m-1}\eta_\ell
    \prod_{j=\ell+1}^{m-1}L_j.
  \]
  The constants $L_\ell$ are fixed before the kernels are approximated. Multiply this bound by the operator norm of the output matrix and choose the $\eta_\ell$ so that $\sup_{u\in K}\norm{\widetilde{\mathcal N}(u)-\cG_\theta(u)}_2<\varepsilon/4$. Adding the four approximation errors proves \eqref{eq:afmuat}.
\end{proof}

\begin{proof}[Proof of Corollary~\ref{cor:moeuat}]
  The radial map $B_s$ is continuous and maps onto the open Frobenius ball of radius $s$. For $0<\norm{W}_F<s$, its inverse is
  \[
    B_s^{-1}(W)=s\operatorname{arctanh}(\norm{W}_F/s)
    \frac{W}{\norm{W}_F},\qquad B_s^{-1}(0)=0.
  \]
  Enlarge the finite frequency set to include the negatives of its modes. On this set, apply the GELU approximation theorem to the real and imaginary entries of these inverse images as functions of the distinct frequency features. A shared hidden layer and separate linear heads suffice. Continuity of $B_s$ gives the desired matrix approximation. Set all expert heads equal; their softmax mixture is then the same matrix. For arbitrary parameters the mixture has Frobenius norm at most $s$. Conjugate extension preserves the bound. When both members of a conjugate pair are stored, the implementation projects their spectral responses. For real inputs this induces the effective symbol
  \[
    R_\theta(k)=\tfrac12\bigl(H_\theta(k)
    +\overline{H_\theta(-k)}\bigr),
  \]
  where $H_\theta$ is the mixed symbol before projection. Its Frobenius norm is at most $s$. On a discrete grid, paired indices are taken modulo the grid dimensions. For any conjugate-symmetric target $S$, the error of $R_\theta$ at $k$ is at most the larger of the errors of $H_\theta$ at $k$ and $-k$. Self-conjugate modes are treated by taking the real part. Thus the real-output projection preserves finite frequency approximation.

  For Gaussian Fourier features, write $\gamma(k)=(\sin(2\pi BDk),\cos(2\pi BDk))$, where $D$ is a fixed nonsingular scale matrix and $B$ has one or more independent standard Gaussian rows. For $k\ne k'$, equality of the features requires every component of $BD(k-k')$ to be an integer. Even its first component is a nondegenerate Gaussian variable, so this event has probability zero. There are only countably many pairs of integer modes. The features therefore distinguish all modes almost surely, and Theorem~\ref{thm:afmuat} applies.
\end{proof}

An $H\times W$ FFT reference grid uses frequency inputs $(2k_1/H,2k_2/W)$. The continuous model retains this scale. The periodic coordinate features used for temporal problems provide an injective embedding of the corresponding torus.

\subsection{Reconstruction error}\label{app:reconstruction}

\begin{proof}[Proof of Theorem~\ref{thm:error}]
  With $c(u)=A_u\cG(u)$, write
  \[
    \begin{aligned}
      \cG(u)-\widehat{\cG}(u) ={} & (I_Y-D_uA_u)\cG(u) +D_u(c(u)-\iota_N\Pi_Nc(u)) \\
                                  & +D_u\iota_N\bigl(\Pi_Nc(u)-Q(\Pi_ME(u))\bigr).
    \end{aligned}
  \]
  Take norms, use $\norm{\iota_N}=1$, and take the supremum over $u\in K$.
\end{proof}

\subsection{Fourier duality and separate gates}\label{app:fourier}

Let $\T^d=(\R/\mathbb Z)^d$ have normalized Lebesgue measure, and set $Y=L^2(\T^d;\mathbb C)$. Write $e_k(x)=\exp(2\pi i k\cdot x)$ and $\mathcal Ff=(\ip{f}{e_k})_{k\in\mathbb Z^d}$. In this subsection $\elltwo$ is the complex coefficient space indexed by $\mathbb Z^d$. Let $M_gf=gf$ denote multiplication. Suppose that $a_u\in L^\infty(\T^d;\R)$ satisfies
\begin{equation}\label{eq:gatebounds}
  0<m\leq \abs{a_u(x)}\leq M<\infty
  \quad\text{for almost every }x\text{ and every }u.
\end{equation}
Define
\[
  \varphi_k^u=a_u e_k,
  \qquad
  \psi_k^u=a_u^{-1}e_k.
\]

\begin{proposition}[Explicit dual modulated Fourier system]\label{prop:fourier}
  Under \eqref{eq:gatebounds}, $\{\varphi_k^u\}$ is a Riesz basis with frame bounds $m^2$ and $M^2$, and $\{\psi_k^u\}$ is its canonical dual. In particular,
  \begin{equation}\label{eq:fourierrecon}
    f=\sum_{k\in\mathbb{Z}^d}\ip{f}{\varphi_k^u}\,\psi_k^u
    =a_u^{-1}\mathcal{F}^{-1}\mathcal{F}(a_uf),
    \qquad f\in L^2(\T^d).
  \end{equation}
  For every bounded linear coefficient operator $R:\elltwo\to\elltwo$, the resulting layer is
  \begin{equation}\label{eq:modop}
    T_u=M_{a_u}^{-1}\mathcal{F}^{-1}R\mathcal{F}M_{a_u}.
  \end{equation}
\end{proposition}

\begin{proof}
  Multiplication by $a_u$ is bounded and invertible, so it maps the Fourier orthonormal basis to a Riesz basis. Parseval's identity gives
  \[
    m^2\norm{f}_2^2\leq\sum_k\abs{\ip{f}{\varphi_k^u}}^2
    =\norm{a_uf}_2^2\leq M^2\norm{f}_2^2.
  \]
  The analysis operator is $A_u=\mathcal F M_{a_u}$, so $A_u^*A_u=M_{a_u^2}$. Its canonical synthesis is therefore $D_u=M_{a_u^{-1}}\mathcal F^{-1}$. Hence
  \[
    \sum_k\ip{f}{\varphi_k^u}\psi_k^u
    =a_u^{-1}\mathcal{F}^{-1}\mathcal{F}(a_uf)=f
  \]
  in $L^2$. Finally, $T_u=D_uRA_u$ gives \eqref{eq:modop}.
\end{proof}

\begin{proposition}[Reconstruction with separate gates]\label{prop:gates}
  Let $a_u,b_u$ be real bounded measurable gates and set $A_uf=\mathcal F(a_uf)$ and $D_uc=b_u\mathcal F^{-1}c$. Then
  \[
    D_uA_u=M_{b_ua_u},
    \qquad
    \norm{I-D_uA_u}=\norm{1-b_ua_u}_\infty.
  \]
  The systems $\{a_ue_k\}$ and $\{b_ue_k\}$ are dual frames precisely when $a_ub_u=1$ almost everywhere. If both gate families are uniformly bounded, Theorem~\ref{thm:error} applies with $\delta=\sup_u\norm{1-b_ua_u}_\infty$.
\end{proposition}

\begin{proof}
  Composition gives $D_uA_uf=b_ua_uf$. The norm identity follows because the norm of a multiplication operator is the essential supremum of the absolute value of its multiplier. Exact reconstruction is equivalent to $a_ub_u=1$ almost everywhere. In that case boundedness of both gates also gives bounded reciprocals, so both systems are Riesz bases and are dual to each other.
\end{proof}

If $b_u^{-1}\in L^\infty$, synthesis by $b_u$ reconstructs $f$ from $\mathcal F(f/b_u)$, even when $a_ub_u\ne1$. Theorem~\ref{thm:uat} therefore applies whenever these target coefficients depend continuously on $E(u)$ and synthesis is uniformly bounded.

The parameterization $a_u=\exp(s_u)$, $\abs{s_u}\leq B$, gives frame bounds $e^{-2B}$ and $e^{2B}$ with exact synthesis gate $a_u^{-1}$.

\Needspace{4\baselineskip}
\section{Gate and spectral implementation errors}\label{app:gateerror}

\begin{proof}[Proof of Theorem~\ref{thm:gateerror}]
  The shell $|k|_\infty=n$ contains $O(n^{d-1})$ points, so $C_{\mu,d}<\infty$ for $d\leq3$, by comparison with $\sum_{n\geq1}n^{d-5}$. Cauchy-Schwarz gives
  \[
    \norm{S_Nf}_\infty
    \leq\sum_{|k|_\infty\leq N}
    \frac{|\widehat f(k)|}{\mu+4\pi^2|k|^2}
    \leq C_{\mu,d}\norm{f}_2.
  \]
  For real $g\in L^\infty(\T^d)$, it follows that
  \[
    \norm{M_gS_N}\leq C_{\mu,d}\norm{g}_2,
    \qquad \norm{S_NM_g}=\norm{M_gS_N},
  \]
  where the equality uses self-adjointness of $S_N$ and $M_g$. Decompose
  \[
    \begin{aligned}
      T_q-\widetilde T_{q,N} ={} & T_q-T_{q,N}+M_{b_q-\widetilde b_q}S_NM_{a_q} \\
                                 & +M_{\widetilde b_q}S_NM_{a_q-\widetilde a_q} +M_{\widetilde b_q}(S_N-\widetilde S_N)M_{\widetilde a_q}.
    \end{aligned}
  \]
  The first term is bounded by \eqref{eq:adaptiveupper}. The other three terms are bounded, respectively, by
  \[
    C_{\mu,d}\norm{b_q-\widetilde b_q}_2,\qquad
    C_{\mu,d}B_*\norm{a_q-\widetilde a_q}_2,\qquad
    A_*B_*\norm{S_N-\widetilde S_N},
  \]
  using $\norm{a_q}_\infty\leq1$. Taking the supremum in $q$ proves \eqref{eq:gateerror}.
\end{proof}

If $\operatorname{ran}(\widetilde S_N)\subseteq\operatorname{ran}P_N$, then $\operatorname{ran}\widetilde T_{q,N}\subseteq M_{\widetilde b_q}\operatorname{ran}P_N$, whose dimension is at most $m_N$. The stated rate follows from \eqref{eq:gateerror} and $(N+1)^{-2}=O(m_N^{-2/d})$.

\section{Training and implementation settings}\label{app:training}

The Darcy fields are subsampled from $421\times421$ to $85\times85$ with stride 5. Navier--Stokes uses the FNO vorticity dataset with viscosity $10^{-5}$ and 20 saved states. The PDEBench Burgers data contain 10,000 trajectories on 1,024 spatial points with 201 time samples; strides 4 in space and 5 in time give the discretization in Table~\ref{tab:setup}. Airfoil and Pipe retain the structured meshes provided with Geo-FNO. For Airfoil and Pipe, we use the first 1,000 samples for training and the last 200 for testing in Table~\ref{tab:main}. When evaluated on samples 1,001--1,200, the same AFM checkpoints yield relative $L^2$ errors of $5.205\pm0.415$ and $3.198\pm0.117$, respectively, in the units of Table~\ref{tab:main}.

We report AFM test errors for seeds 42, 43, and 44. The Burgers baselines in Table~\ref{tab:main} use seed 42. The individual examples in Figures~\ref{fig:afm-construction}(a), \ref{fig:fields}, and~\ref{fig:modulation} use models trained with seed 42.

Each AFM block in the five main models (Table~\ref{tab:afm-config}) has separate analysis and synthesis gates and four frequency experts.

\begin{table}[htbp]
  \centering\small\setlength{\tabcolsep}{3pt}\medmuskip=1mu
  \caption{Architecture and recorded training cost of the main AFM models. Parameter counts are in millions of trainable real scalars, counting two per complex scalar and shared parameters once. Epoch times are averaged over 500 epochs. They exclude initialization, checkpoint writing, and final evaluation.}
  \label{tab:afm-config}
  \begin{tabular}{@{}lccccc@{}}
    \toprule
    Task                & Darcy         & Airfoil       & Pipe           & Navier--Stokes  & Burgers \\
    \midrule
    AFM blocks          & 4             & 4             & 4              & 8               & 4 \\
    Hidden channels $C$ & 32            & 32            & 32             & 48              & 32 \\
    Parameters (M)      & 1.195         & 1.195         & 1.195          & 5.342           & 1.195 \\
    Time per epoch (s)  & 6.65          & 7.90          & 10.56          & 31.58           & 18.62 \\
    \bottomrule
  \end{tabular}
\end{table}

\begin{table}[!htbp]
  \centering\small\setlength{\tabcolsep}{3pt}
  \caption{Parameter counts and training times on Burgers. Epoch times are averaged over 500 epochs per run on a single NVIDIA GeForce RTX 5090, with three runs for AFM and one per baseline.}
  \label{tab:burgers-cost}
  \begin{tabular}{@{}lrr@{\hspace{1.4em}}lrr@{}}
    \toprule
    Method       & Params (M) & s/epoch        & Method               & Params (M) & s/epoch \\
    \midrule
    \textbf{AFM} & 1.195      & 18.62          & OFormer              & 0.661      & 85.25 \\
    MgNO         & 0.512      & 26.74          & LNO                  & 5.075      & 290.16 \\
    FNO          & 0.550      & 8.63           & LinearNO             & 3.328      & 166.75 \\
    HPM          & 1.806      & 68.56          & F-FNO                & 0.942      & 66.04 \\
    U-NO         & 1.576      & 240.88         & MWT                  & 0.500      & 20.53 \\
    GNOT         & 0.504      & 58.74          & AM-FNO (MLP)         & 0.587      & 12.43 \\
    Transolver   & 4.909      & 184.46         & U-Net                & 2.708      & 17.65 \\
    LSM          & 7.661      & 509.45         &                      &            &       \\
    \bottomrule
  \end{tabular}
\end{table}

The input and coordinate features are concatenated before a pointwise affine lift to $C$ channels. Darcy, Airfoil, and Pipe use reference-grid coordinates on $[0,1]^2$ as features. The Airfoil and Pipe inputs are the physical mesh coordinates. For Burgers and Navier--Stokes, the coordinate features are $\sin(2\pi x_j)$ and $\cos(2\pi x_j)$ for each spatial coordinate $x_j$. For Burgers we retain the source-grid offset. The padding width per spatial axis is 9 for Darcy, 8 for Airfoil and Pipe, and 0 for Burgers and Navier--Stokes. Padding is added on the lower and right edges after lifting and removed before output projection.

The five main AFM models and the AFM trained on the $32^2$ grid use the residual update in \eqref{eq:afm:residual}. The two gate predictors and $\Phi_\ell$ have widths $C\to4C\to C$, with GELU between the affine layers. Both gate predictors also apply $\tanh$ to their outputs. The output projection has widths $C\to4C\to1$ with GELU. All these maps act pointwise and include biases.

At training resolution, each layer generates its kernel on the full real-FFT grid. On a two-dimensional padded grid of size $H\times W$, we use $\xi=(2k_1/H,2k_2/W)$ with signed index $k_1$ and $B\in\mathbb R^{32\times2}$. For Burgers, $\xi=2k/W$ and $B\in\mathbb R^{32\times1}$. In both cases, the 64 features are $[\sin(2\pi B\xi),\cos(2\pi B\xi)]$, with $B$ a fixed matrix of independent standard Gaussian entries. A shared affine map to 32 units followed by GELU feeds four pairs of affine heads for the real and imaginary matrix entries, with $C^2$ outputs per head, and a four-output softmax router. Each expert is radially bounded in Frobenius norm by 10 before mixing, as in Corollary~\ref{cor:moeuat}. The router depends only on frequency. Parameters and random projections are separate across layers.

\Needspace{3\baselineskip}
The input-independent gates use $C$ positional features formed by concatenating $\sin(2\pi B_{\rm pos}p)$ and $\cos(2\pi B_{\rm pos}p)$. Here $p=(y,x)$ and $B_{\rm pos}\in\mathbb R^{(C/2)\times2}$ has independent standard Gaussian entries. We use $C=32$ for Darcy and $C=48$ for Navier--Stokes. Within each task, a single $B_{\rm pos}$ is shared by both gate predictors in all layers and held fixed across the three runs. The gate predictors use the reference initialization and remain trainable. All other architecture and training settings match the corresponding AFM reference in Table~\ref{tab:gate-spectral}.

Training uses AdamW with weight decay $10^{-4}$ and OneCycleLR with peak learning rate $10^{-3}$ for 500 epochs. A batch contains four fields for a static task, four trajectories for Navier--Stokes, or 32 trajectories for Burgers. This gives 125,000 updates per main or transfer run, except for Burgers, which uses 141,000. We clip the gradient norm at 1.

Normalization statistics are computed from the training set, per grid point for Darcy and globally per variable for the other tasks. The loss is the spatial relative $L^2$ error in physical units, averaged over samples for static tasks and over one-step predictions for temporal tasks. We train the ten-frame AFM to predict each of frames 11--20 from the preceding ten observed fields. The single-frame Navier--Stokes experiments use all 19 consecutive frame pairs per trajectory. Burgers uses 40 consecutive pairs.

Direct fine-grid evaluation preserves the training frequency-coordinate scale and integer frequency correspondence, with zero response outside the training band in the Fourier branch. The pointwise maps and modulation are evaluated on the target grid.

The FNO transfer baseline uses 12 Fourier modes per axis and an output projection of width 128. Its layers add spectral and pointwise affine branches, with ReLU after the first seven layers; the output projection also uses ReLU. Input coordinates, data splits, single-step training, optimizer settings, and final-checkpoint selection match the AFM transfer experiment.

\FloatBarrier

\Needspace{8\baselineskip}
\section{Metrics and comparison protocols}\label{app:metrics}

\subsection{Relative errors}\label{app:relativeerrors}

Let $y_i$ and $\widehat y_i$ denote a test target and prediction after inverse normalization, and set $\varepsilon=10^{-12}$. For a static sample,
\begin{equation}\label{eq:staticmetric}
  r_i=\frac{\norm{\widehat y_i-y_i}_2}
  {\max\{\norm{y_i}_2,\varepsilon\}},\qquad
  e=\frac{1}{n_{\rm test}}\sum_{i=1}^{n_{\rm test}}r_i.
\end{equation}
Here $\norm{\cdot}_2$ is the Euclidean norm over all prediction nodes. For Airfoil and Pipe we weight all mesh nodes equally.

For a predicted trajectory of length $L$ following frame $s_0$, define
\begin{equation}\label{eq:trajectorymetric}
  r_i^{\rm traj}=
  \frac{\left(\sum_{j=1}^{L}
  \norm{\widehat y_{i,s_0+j}-y_{i,s_0+j}}_2^2\right)^{1/2}}
  {\max\left\{\left(\sum_{j=1}^{L}\norm{y_{i,s_0+j}}_2^2\right)^{1/2},
  \varepsilon\right\}},\qquad
  e=\frac{1}{n_{\rm test}}\sum_i r_i^{\rm traj}.
\end{equation}
At forecast step $j$, the mean spatial error is
\begin{equation}\label{eq:stepmetric}
  e_j=\frac{1}{n_{\rm test}}\sum_i
  \frac{\norm{\widehat y_{i,s_0+j}-y_{i,s_0+j}}_2}
  {\max\{\norm{y_{i,s_0+j}}_2,\varepsilon\}}.
\end{equation}
For temporal results from our runs, Table~\ref{tab:main} and the Navier--Stokes column of Table~\ref{tab:gate-spectral} report \eqref{eq:trajectorymetric}. Figure~\ref{fig:temporal} and the first- and tenth-step errors in Section~\ref{sec:ablation} use $e_j$.

For resolution transfer, we evaluate \eqref{eq:trajectorymetric} in Fourier coordinates using Parseval's identity.

\subsection{Sources of published results}\label{app:sources}

The table below lists the sources of the published values in Table~\ref{tab:main}. We trained and tested the models for the remaining baseline entries, including all Burgers baselines reported in the table. D, A, P, and NS denote Darcy, Airfoil, Pipe, and Navier--Stokes.

\smallskip
\begin{center}
  \small
  \begin{tabular}{@{}>{\raggedright\arraybackslash}p{0.32\linewidth}@{\hspace{1em}}>{\raggedright\arraybackslash}p{\dimexpr0.68\linewidth-1em\relax}@{}}
    \toprule
    Numerical source                     & Entries in Table~\ref{tab:main} \\
    \midrule
    Xiao et al.~\cite[Table~2]{amfno}    & FNO (D). Geo-FNO, LSM, OFormer, AM-FNO, F-FNO (D/A/P). AM-FNO (NS). \\
    Yue et al.~\cite[Table~1]{hpm}       & GNOT, Transolver, HPM (D/A). Geo-FNO (NS). \\
    Wu et al.~\cite[Table~2]{transolver} & GNOT, Transolver (P). U-NO (D/A/P). MWT (A/P). \\
    Hu et al.~\cite[Table~1]{linearno}   & LinearNO (A/P). LNO (D, published reproduction). \\
    Yang et al.~\cite[Table~1]{lrsa}     & HPM (P). \\
    Wu et al.~\cite[Table~2]{lsm}        & U-Net (D/A/P). LSM (NS). The authors' repository README identifies the metric as relative $L^2$ error. \\
    Wang and Wang~\cite[Table~8]{lno}    & LNO (A/P/NS), F-FNO and GNOT (NS). Means over five trials. \\
    Tiwari et al.~\cite[Table~1]{lamo}   & U-Net (NS). \\
    \bottomrule
  \end{tabular}
\end{center}
\smallskip

\bigskip

\FloatBarrier

\section*{Code and data availability}
The source code for AFM is publicly available at \url{https://github.com/XJTU-AI4SciComp-Lab/afm-operator-learning-paper-code}.
Version~1.0.1 is archived on Zenodo at \url{https://doi.org/10.5281/zenodo.25473578}.
For all five benchmarks in Table~\ref{tab:main}, the repository includes the AFM training configurations and the relative $L^2$
test errors obtained with each of the three random seeds. Instructions for downloading and preprocessing the benchmark
datasets are provided in the repository.

\section*{Disclosure on AI Use}
The authors used OpenAI Codex to improve the exposition of the manuscript, check mathematical statements and references, and verify benchmark values against the original publications. Codex also assisted in writing and reviewing parts of the code used for comparisons with baseline methods. The authors reviewed and verified all AI-assisted content and assume responsibility for all content of the paper.



\Needspace{6\baselineskip}
\phantomsection

\end{document}